\documentclass[11pt,a4paper]{article}
\usepackage[T1]{fontenc}
\usepackage[utf8]{inputenc}
\usepackage{lmodern}
\usepackage[margin=1in]{geometry}
\usepackage{amsmath,amssymb,amsthm}
\usepackage{booktabs,needspace}
\usepackage[numbers]{natbib}
\usepackage[hidelinks,hypertexnames=false]{hyperref}
\newtheorem{theorem}{Theorem}
\newtheorem{proposition}[theorem]{Proposition}
\newtheorem{corollary}[theorem]{Corollary}

\newcommand{\E}{\mathbb E}
\newcommand{\Prob}{\mathbb P}
\newcommand{\fall}[2]{(#1)_{\underline{#2}}}
\newcommand{\TV}{d_{\mathrm{TV}}}
\newcommand{\Pois}{\operatorname{Pois}}
\newcommand{\Bern}{\operatorname{Bern}}
\newtheorem{question}{Question}[section]

\title{Forbidden Adjacencies in Random Ordered Lists}
\author{%
  Mohit Sharma\textsuperscript{1}\,\href{https://orcid.org/0009-0000-7203-7521}{\textsuperscript{\scriptsize ORCID}}
  \and
  Ksenia Klionovska\textsuperscript{2}\,\href{https://orcid.org/0000-0002-6739-3035}{\textsuperscript{\scriptsize ORCID}}
  \and
  Kirill Klionovski\textsuperscript{1,*}\,\href{https://orcid.org/0000-0002-6124-5744}{\textsuperscript{\scriptsize ORCID}}%
}
\date{}
\hypersetup{pdftitle={Forbidden Adjacencies in Random Ordered Lists},
  pdfauthor={Mohit Sharma; Ksenia Klionovska; Kirill Klionovski}}

\begin{document}
\maketitle
\begin{center}
\small
\textsuperscript{1}Indian Institute of Technology Delhi, New Delhi, India\\
\textsuperscript{2}Empa, Dübendorf, Switzerland\\[0.3em]
\textsuperscript{*}klio@iitd.ac.in
\end{center}

\begin{abstract}
We study random arrangements of a subset of \(n\) distinct labels in \(r\) labeled
nonempty ordered lists. Some labels may remain unused. A directed graph
specifies the forbidden pairs of consecutive labels. Our main result
compares the entire set of forbidden pairs that occur with a set of
positions hit by a random permutation matrix and then independently
retained with probability \(1-r/n\). If the graph has \(O(n)\) arcs,
the total variation error is \(O(n^{-1})\), uniformly in \(r\), jointly
with an independent Poisson approximation for the number of unused
labels. A product depending on the vertex degrees describes the
distribution of the number of occurring forbidden pairs
and explains the Bernoulli terms in the limiting distribution. We also
give an approximation by a finite sum of independent Bernoulli
variables. When \(n-r\) is of order \(n\), the joint Poisson error
has sharp order \(n^{-1}+Q/n^2\), where \(Q\) counts pairs of arcs with
a common head or tail. When the degrees are bounded and both the
number of arcs and \(n-r\) are of order \(n\), we obtain an explicit first correction
to the avoidance probability, with error \(O(n^{-2})\). For unions of
directed cycles, we show how the shortest cycle length at which the
cycle counts differ contributes to the difference in avoidance
probabilities.
\end{abstract}



\section{Introduction}
Consider the problem of placing distinct objects in labeled rows or
stacks, with an order for the objects within each row or stack. Each
row or stack must be nonempty, but some objects may be left aside.
We may also want to forbid certain objects from following one another.
This gives a counting problem that extends adjacency avoidance in
permutations: the lengths of the lists are not fixed, and the set
of used labels is also random. Our aim is to estimate the number of
valid arrangements and to understand how the forbidden pairs affect
this number. The main result replaces the random lists by a simpler
permutation-matrix model, with a bound on the approximation error.

An arrangement consists of \(r\) labeled, nonempty lists of distinct
elements of \([n]=\{1,\ldots,n\}\). Each element appears at most once.
We choose uniformly from the \(A(n,r)\) arrangements, where
\[
 A(n,r)=\sum_{k=r}^n \binom{k-1}{r-1}\fall{n}{k},\qquad 1\le r\le n.
\]
Here \(\fall{x}{j}=x(x-1)\cdots(x-j+1)\), with
\(\fall{x}{0}=1\). The formula follows by ordering the \(k\) used objects
and choosing \(r-1\) breaks in the resulting list. It is the triangle
OEIS A326659 \cite{oeis}. The normalized count \(A(n,r)/r!\) is the binomial
transform of the unsigned Lah numbers considered in \cite[Section 4]{kkr}.

Let \(F\) be a simple loopless digraph on \([n]\). We call an arc \(v\to v'\)
present if \(v'\) immediately follows \(v\) in the same list. Write \(H\)
for the set of present arcs of \(F\), \(X=|H|\), and \(U\) for the number
of unused labels. There are exactly \(n-r-U\) adjacency positions in
an arrangement. A single forbidden arc has probability at most \(1/n\)
of being present, while arcs with the same head or tail cannot be
present together. The number of arrangements avoiding \(F\) is
\(A(n,r)\Prob(X=0)\).

For a single full permutation, adjacency restrictions include the classical
problem of successions \cite{kaplansky,deg} and Omar's graph-indexed
descents \cite{omar}. Omar relates the avoidance count to Hamiltonian paths
in the loopless complement and uses the directed adjacency
overlap of two independent uniform permutations in a
second-moment argument. Gessel \cite[Section~6]{gessel} develops a generalized rook-polynomial framework for adjacency restrictions
in linear permutations.
Tauraso \cite{tauraso} treats a rectangular arrangement
with prescribed row lengths. Given the list lengths, the undirected
adjacency graph is a uniformly embedded path forest, with unused
labels represented by isolated vertices. If \(F\) is symmetric,
\(X\) counts the edges shared by this forest and the underlying undirected
forbidden graph. Since the path forest has maximum degree at most two,
Theorem~1 of Bender and Canfield \cite{bc} gives pointwise
Poisson convergence of the overlap count when both edge
counts are of order \(n\), their overlap mean converges,
and the maximum forbidden degree is \(o(n)\). Our directed model also distinguishes restrictions at heads
and tails and records the particular arcs that occur.

Mendelsohn \cite{mendelsohn} studied asymptotic expansions
for the distribution of the number of occurrences of
restricted conditions in permutations. For permutation-matrix hit counts, the generating function is given
by the classical rook polynomial \cite{kr,shahriari}. The retained hit count has
the law of a random diagonal sum in the model of Roos \cite{roos},
with cell probabilities \(a\mathbf{1}_{\{i\to j\in F\}}\), where
\(a=1-r/n\). We use this connection to compare the two models.

Our main contributions are:
\begin{enumerate}
\item A total variation approximation for the entire set \(H\), jointly
with the unused count \(U\) (Theorem~\ref{thm:transfer}). The error is
\(O(n^{-1})\) for a sparse forbidden graph, uniformly in \(r\), even if
some degrees are linear in \(n\). The result also allows bounded
complex weights on the individual arcs.
\item An explicit first correction for bounded degrees
(Theorem~\ref{thm:joint}). In particular, the avoidance probability
depends at this order on the number \(q\) of incompatible pairs of
arcs, including pairs of opposite arcs.
\item A degree product for the joint count distribution
(Theorem~\ref{thm:degree}). It identifies the Bernoulli components in
the limit when there are vertices with large in- or outdegrees.
We also approximate the count by a finite sum of independent Bernoulli variables (Corollary~\ref{cor:bernoulli}).
\item A comparison of avoidance probabilities for unions of directed
cycles (Theorem~\ref{thm:cycle-lengths}). The first possible
term in the difference comes from the shortest cycle length for
which the two cycle counts differ. We also estimate the error term.
\end{enumerate}
Roos \cite[Theorem~2.1 and Corollary~2.2]{roos}
provides scalar Poisson approximation bounds for the
permutation-matrix model. We prove the sharp order of the
joint approximation error directly using the degree product
and the marginal expansion for \(U\).

\section{Exact counting by path contraction}
For fixed used set \(T\), forgetting the list labels identifies avoiding
arrangements with directed path covers of \(\overline{F[T]}\), the
loopless complement of the induced digraph. Let \(\widehat C(G;x,0)\)
denote the path-only geometric cover polynomial, in which each cover
with \(k\) paths contributes \(x^k\). The existing cover-polynomial
framework \cite{cg,dm,chow} therefore gives
\[
 A(n,r)\E[z^U\mathbf{1}_{\{X=0\}}]
 =r!\sum_{T\subseteq[n]}z^{n-|T|}[x^r]\widehat C(\overline{F[T]};x,0).
\]
For \(z=0\) and \(w=-1\), the identity below, divided by
\(r!\), gives the Lah inversion for directed path covers
obtained by Chen, Li and Wang
\cite[Corollary~3.2]{chenliwang}.
For symmetric digraphs, this is the path-cover duality
of Jumadildayev \cite[Theorem~3.3]{jumadildayev}.
The formula below also accounts for unused labels and
the occurrences of forbidden arcs.

\begin{proposition}[Exact joint counting formula]\label{prop:exact}
	Let \(\mathcal P(F)\) be the sets of arcs in \(F\) whose nontrivial components
	are vertex-disjoint directed paths. Include the empty set with zero
	components. Write \(j=|S|\) and \(c=c(S)\) for the number of nontrivial
	components. Then
	\[
	A(n,r)\E[z^U(1+w)^X]=
	\sum_{S\in\mathcal P(F)} w^j
	\sum_{u=0}^{n-j-r}
	\binom{n-j-c}{u}(n-j-u)!
	\binom{n-j-u-1}{r-1}z^u .
	\tag{1}\label{eq:exact}
	\]
	An inner sum with negative upper limit is zero and a binomial coefficient
	is zero when its lower argument exceeds its upper argument.
\end{proposition}
\begin{proof}
The expansion of \((1+w)^X\) selects a set \(S\) of present arcs.
Such a set cannot contain a directed cycle or two arcs with the same
head or the same tail. For a feasible set, contract each of its \(c\) paths to one
ordered block, reducing \(n\) objects to \(n-j\) blocks and ordinary
objects. The \(c\) path blocks must be used. Choose \(u\) unused objects
from the others, order the \(n-j-u\) used blocks and objects, and
insert \(r-1\) breaks. Expansion of the blocks uniquely recovers the
original arrangement.
\end{proof}

The path-set coefficients in \eqref{eq:exact} also come from the
cycle-path indicator polynomial of \(F\) \cite{dm}. Set the cycle
variables to zero, assign weight \(v\) to an isolated vertex, and
assign weight \(t w^{i-1}\) to a path on \(i\ge2\) vertices. The resulting
polynomial is \(\sum_{S\in\mathcal P(F)}w^{|S|}t^{c(S)}
v^{n-|S|-c(S)}\). The inner sum in \eqref{eq:exact} transforms these
coefficients into counts of completed labeled lists.

Write \(s=n-r\), \(a=s/n\), and \(m=|E(F)|\). For \(U=u\), put \(K=n-u\).
The conditional law is uniform among arrangements using exactly \(K\)
labels. If \(S\in\mathcal P(F)\) has \(j\) arcs and \(c\) nontrivial paths,
\begin{equation}
 p_{j,c}(u)=\Prob(S\subseteq H\mid U=u)=
 \frac{\fall{K-j}{c}}{\fall{n}{j+c}}\,
 \frac{\fall{K-r}{j}}{\fall{K-1}{j}} .
 \tag{2}\label{eq:conditional}
\end{equation}
Here the expression for \(j>0\) applies when \(K\ge j+c\) and
\(K-j\ge r\). Otherwise the probability is zero. For \(j=0\) it is one.
Indeed, divide the \(u\)-summand of \eqref{eq:exact} for the given \(S\)
by the analogous summand for \(S=\varnothing\); cancellation gives
\eqref{eq:conditional}. The two factors imply
\(p_{j,c}(u)\le 1/\fall{n}{j}\) whenever \(1\le j\le n\).
The weights of the unused count, relative to the weight at \(u=0\), are
\begin{equation}
 t_u=\frac1{u!}\frac{\fall{s}{u}}{\fall{n-1}{u}}\le\frac1{u!},
 \qquad 0\le u\le s,
 \tag{3}\label{eq:weights}
\end{equation}
with \(t_0=1\) and \(t_u=0\) for \(u>s\).

\section{A permutation-matrix approximation}\label{sec:transfer}
Write \(\TV\) for total variation distance and \(\mathcal L(Z)\) for
the law of a random variable \(Z\). For two discrete laws with mass
functions \(p,q\), their distance is \(\frac12\sum_t|p(t)-q(t)|\).
Let \(\pi\) be a uniform permutation of \([n]\). Form \(H_\pi\) by
including a forbidden arc \(v\to v'\) if \(\pi(v)=v'\) and an
independent Bernoulli trial of parameter \(a\) succeeds. Use separate
trials for all arcs, independent of \(\pi\). A set \(S\) can be contained
in \(H_\pi\) precisely when its tails are distinct and its heads are
distinct, apart from the degenerate case \(a=0\). Such sets are matchings
in the bipartite graph \(B_F\) with a tail copy and a head copy of every
label and an edge for each forbidden arc.

\begin{theorem}[Approximation of the marked set]\label{thm:transfer}
For each fixed \(M>0\), uniformly over \(1\le r\le n\) and \(F\) with
\(m\le Mn\),
\[
 \TV\bigl(\mathcal L(U,H),\ \Pois(a)\otimes\mathcal L(H_\pi)\bigr)
 \le C_M/n .
\]
Moreover, for each fixed \(R\ge1\), uniformly over complex \(z,w_e\)
with \(|z|,|w_e|\le R\),
\begin{equation}
 \E\!\left[z^U\prod_{e\in H}(1+w_e)\right]
 =e^{a(z-1)}\!
  \sum_{S\text{ matching in }B_F}\prod_{e\in S}\frac{a w_e}{n}
  +O_{M,R}(n^{-1}).
 \tag{4}\label{eq:matching}
\end{equation}
\end{theorem}

\begin{proof}
Write \(L=\lfloor\log n\rfloor\), with the natural logarithm. We assume
\(n\ge4L+2\) and \(n\ge4e^2R^2M\). Enlarging the constants covers
the finitely many smaller values of \(n\).

\smallskip
\noindent\textit{Step 1. Containment probabilities for small sets.}
For an arc set \(S\), define
\[
 b_u(S)=\Prob(S\subseteq H\mid U=u),\qquad
 \widetilde b(S)=\Prob(S\subseteq H_\pi).
\]
Both are zero if \(S\) is not a matching in \(B_F\).
For a path set with \(j\) arcs and \(c\) components, \(b_u(S)\) is given
by \eqref{eq:conditional}. Suppose \(u\le\min(s,L)\) and \(1\le j\le L\).
The first factor in \eqref{eq:conditional} is
\[
 \frac{\fall{n-u-j}{c}}{\fall n{j+c}}
 =n^{-j}\left(1+O\bigl((1+u+j)^2/n\bigr)\right).
\]
Indeed, each normalized factor in the numerator and denominator differs
from one by \(O((1+u+j)/n)\), and there are at most \(3j\) such factors.
The second factor is the product of
\((s-u-i)_+/(n-u-1-i)\) for \(0\le i<j\), where \(x_+=\max(x,0)\).
This product is zero if there are too few available adjacency positions.
Each factor lies in \([0,1]\) and differs from \(a\) by
\(O((1+u+j)/n)\). The difference of two products of numbers in
\([0,1]\) is bounded by the sum of the differences of their factors.
Thus
\begin{equation}
 \left|p_{j,c}(u)-(a/n)^j\right|
 \le Cn^{-j}(1+u+j)^2/n .
 \tag{5}\label{eq:smallsets}
\end{equation}
For a matching of size \(j\), \(\widetilde b(S)=a^j/\fall n j\).
The same expansion of the denominator gives
\(\left|\widetilde b(S)-(a/n)^j\right|\le
Cn^{-j}(1+j)^2/n\) for \(j\le L\).

For all \(1\le j\le n\), the geometric mean of the largest \(j\)
integers in \([n]\) is at least \((n!)^{1/n}\ge n/e\).
Hence both containment probabilities are at most \((e/n)^j\).
Since \(\binom mj\le m^j/j!\), we have, for either probability,
\[
 \sum_{|S|=j} R^j b_u(S)\le \frac{(eMR)^j}{j!},
 \qquad
 \sum_{|S|=j} R^j\widetilde b(S)\le \frac{(eMR)^j}{j!}.
\]
The sum of these bounds for \(j>L\) decays faster than any fixed
negative power of \(n\), for fixed \(M,R\).
The same bounds apply to \((a/n)^j\) on matchings.

\smallskip
\noindent\textit{Step 2. Matchings containing a directed cycle.}
A matching in \(B_F\) that is not a path set contains at least one
directed cycle, so its actual containment probability is zero.
Let \(A\) be the adjacency matrix of \(F\), and let \(N_\ell\)
be its number of directed cycles of length \(\ell\ge2\).
Each such cycle contributes \(\ell\) closed walks to
\(\operatorname{tr}(A^\ell)\). By the Cauchy--Schwarz inequality
for the Frobenius norm and its submultiplicativity,
\[
 N_\ell\le \frac{\operatorname{tr}(A^\ell)}{\ell}
 \le\frac{\|A\|_F^\ell}{\ell}=\frac{m^{\ell/2}}{\ell}.
\]
Put \(x=eR/n\). For a fixed cycle with \(\ell\) arcs, the sum of
\(x^{|S|}\) over all subsets containing that cycle is
\[
 \sum_{j=\ell}^{m}\binom{m-\ell}{j-\ell}x^j
 =x^\ell(1+x)^{m-\ell}\le x^\ell(1+x)^m
\]
by the binomial theorem. Summing over all cycles may count a matching
more than once, which is harmless for an upper bound. The contribution
of matchings that are not path sets is at most
\[
 \sum_{\ell=2}^n \frac{m^{\ell/2}}{\ell}x^\ell(1+x)^m
 \le e^{eMR}\sum_{\ell=2}^n\frac{\rho^\ell}{\ell},
 \qquad \rho=eR\sqrt{M/n}.
\]
By our assumption on \(n\), \(\rho\le1/2\). The last sum is at most
\(\rho^2/[2(1-\rho)]\le\rho^2=O_{M,R}(n^{-1})\).

\smallskip
\noindent\textit{Step 3. A bound for all subsets.}
For the path sets with \(j\le L\), sum the error in
\eqref{eq:smallsets} and the corresponding proxy error using
\(\binom mj\le m^j/j!\). The resulting sum is bounded by a constant
times \((1+u)^2/n\), since
\(\sum_{j\ge0}(MR)^j(1+j)^2/j!<\infty\).
The tails from Step 1 and the cycle contribution from Step 2 give
\begin{equation}
 \sum_{S\subseteq E(F)} R^{|S|}|b_u(S)-\widetilde b(S)|
 \le C_{M,R}(1+u)^2/n,\qquad 0\le u\le\min(s,L).
 \tag{6}\label{eq:weighted}
\end{equation}
The same bound holds if we replace \(\widetilde b(S)\) by
\((a/n)^{|S|}\mathbf{1}_{\{S\text{ matching in }B_F\}}\).
For all other \(u\) with positive probability, the left sides are
bounded by a constant, by the factorial majorant of Step 1.

\smallskip
\noindent\textit{Step 4. The unused count.}
We compare the law of \(U\) to \(\Pois(a)\).
For \(u\le L\), the factors \((s-i)_+/(n-1-i)\) in
\eqref{eq:weights} lie in \([0,1]\). Comparing their product to
\(a^u\), as in Step 1, gives an error \(O((1+u)^2/n)\).
This also holds for \(u>s\), when the product is zero.
After division by \(u!\), summation with weight \(R^u\) gives
\[
 \sum_{u\ge0}R^u\left|t_u-\frac{a^u}{u!}\right|=O_R(n^{-1}),
\]
using the factorial tails for \(u>L\). In particular, the two
normalizing constants \(\sum_u t_u\) and \(e^a\) are at least one
and differ by \(O(n^{-1})\). Dividing by these constants yields
\[
 \sum_{u\ge0} R^u
 \left|\Prob(U=u)-e^{-a}\frac{a^u}{u!}\right|=O_R(n^{-1}).
\]

\smallskip
\noindent\textit{Step 5. The joint laws.}
For two laws \(P_1,P_2\) on subsets of a finite set, write \(b_i(S)\)
for their containment probabilities. Inclusion--exclusion gives
the probability of an exact set \(T\) as
\(\sum_{S\supseteq T}(-1)^{|S|-|T|}b_i(S)\).
Taking absolute values and summing over \(T\) gives
\[
 \TV(P_1,P_2)\le\tfrac12\sum_S2^{|S|}|b_1(S)-b_2(S)|.
\]
Apply this conditionally on \(U\) using \eqref{eq:weighted} with
\(R=2\). The bound \(\Prob(U=u)\le1/u!\) ensures that
\(\E[(1+U)^2]\) is uniformly bounded, and the probability of
\(U>L\) is negligible. Averaging the conditional distance gives
an error \(O_M(n^{-1})\) to the product law of \(U\) and \(H_\pi\).
Replacing the law of \(U\) by \(\Pois(a)\) using Step 4 proves
the first claim.

Finally, expand the product \(\prod_{e\in H}(1+w_e)\) as a sum
over containment events. Use the second bound of Step 3 and average
with weights \(z^u\Prob(U=u)\). The same factorial bound controls
the tail for \(u>L\). The matching sum is bounded in absolute
value by \(e^{MR}\). Step 4 replaces \(\E[z^U]\) by
\(e^{a(z-1)}\) with error \(O_R(n^{-1})\).
This proves \eqref{eq:matching}.
\end{proof}

\begin{corollary}[Sharpness of the marked-set rate]\label{cor:transfer-sharp}
If \(n\) is even and \(F\) consists of \(n/2\) disjoint reciprocal
pairs, then
\[
 \TV(\mathcal L(H),\mathcal L(H_\pi))
 \ge \frac{a^2}{2(n-1)}-O(n^{-2}).
\]
\end{corollary}
\begin{proof}
A reciprocal pair cannot be contained in \(H\). Each such pair is
contained in \(H_\pi\) with probability \(a^2/\fall n2\).
Two distinct pairs are both contained with probability
\(a^4/\fall n4\) for \(n\ge4\).
The first two terms of inclusion--exclusion give a lower bound
\[
 \frac{n}{2}\frac{a^2}{\fall n2}
 -\binom{n/2}{2}\frac{a^4}{\fall n4}
 =\frac{a^2}{2(n-1)}-O(n^{-2})
\]
for the probability that \(H_\pi\) contains at least one complete pair.
The corresponding probability for \(H\) is zero.
\end{proof}

\section{First correction for bounded degrees}
Put \(\lambda=ma/n\). Let \(q\)
be the number of unordered pairs of arcs with a common head, a common
tail, or opposite directions between the same two vertices. Thus
\[
 q=\sum_{v\in[n]}\left[\binom{d^+(v)}{2}+\binom{d^-(v)}{2}\right]
    +\#\{\text{directed cycles of length two}\}.
\]
These three types of arc pairs are disjoint. For \(m,s>0\), set
\[
 D=\frac1n-\frac1{2s}-\frac1{2m}-\frac{q}{m^2}.
\]
\Needspace{12\baselineskip}
\begin{theorem}[Joint Poisson expansion]\label{thm:joint}
Fix \(\varepsilon>0\), \(\Delta<\infty\) and \(R\ge 1\). Suppose
\(s,m\ge\varepsilon n\) and the total degree of every vertex of \(F\) is
at most \(\Delta\). Then uniformly for \(|z|,|w|\le R\) as \(n\to\infty\),
\begin{align*}
 \E[z^U(1+w)^X]
 &=e^{a(z-1)+\lambda w}
 \left[1+\frac{a(z-1)}n
 +\frac{a^2}{2}(z^2-1)\left(\frac1n-\frac1s\right)\right.\\[-3pt]
 &\hspace{38mm}\left.
 +\frac{\lambda w(1-z)}n+\lambda^2 w^2 D\right]
 +O_{\varepsilon,\Delta,R}(n^{-2}).
\end{align*}
In particular, the avoidance probability is
\[
 \Prob(X=0)=e^{-\lambda}\bigl(1+\lambda^2 D\bigr)
       +O_{\varepsilon,\Delta}(n^{-2}).
 \tag{7}\label{eq:avoid}
\]
If \(a\) and \(\lambda\) converge, \(U\) and \(X\) converge jointly to
independent Poisson variables with these limiting means.
\end{theorem}

\begin{proof}
The constants in this proof may depend on \(\varepsilon,\Delta,R\).
Put \(L=\lfloor\log n\rfloor\). By the factorial bounds in the
proof of Theorem~\ref{thm:transfer}, we can restrict the joint
expectation to \(u,j\le L\). The error is smaller than any fixed
inverse power of \(n\). As \(s,m\ge\varepsilon n\), both are much
larger than \(L\) for sufficiently large \(n\). This also allows
us to expand terms containing \(1/s\) and \(1/m\) to first order,
with errors of order \(n^{-2}\) times polynomials in \(u,j\).

We first consider path sets consisting of \(j\) separate arcs, so
that \(c=j\). For \(u,j\le L\), expanding the falling factorials in
\eqref{eq:conditional} gives
\[
 p_{j,j}(u)=\left(\frac{s}{n^2}\right)^j
 \left[1+\frac{j^2}{n}-\frac{ju}{s}
             -\frac{\binom j2}{s}
             +O\!\left(\frac{(1+u+j)^4}{n^2}\right)\right].
 \tag{8}\label{eq:secondconditional}
\]
For clarity, the four falling factorials in \eqref{eq:conditional}
give the following first-order terms, respectively:
\[
 -\frac{ju+j^2+\binom j2}{n},\quad
 \frac{\binom{2j}2}{n},\quad
 -\frac{ju+\binom j2}{s},\quad
 \frac{ju+j+\binom j2}{n}.
\]
Their sum gives the correction in \eqref{eq:secondconditional}.
The expansions are products of factors \(1+x_i\) with
\(\sum_i|x_i|=O((1+u+j)^2/n)\), so the omitted terms are uniformly
of order \((1+u+j)^4/n^2\).
If \(c<j\), the ratio \(p_{j,c}/p_{j,j}\) is the product of the
\(j-c\) factors \((n-j-i)/(K-j-i)\), for \(c\le i<j\).
Each differs from one by \(O(u/n)\). Thus the relative change is
\(O(ju/n)\).

Next we count path sets with \(j\) arcs. Choose a uniform
\(j\)-subset of the \(m\) arcs. For each incompatible pair, the
probability of containing it is \(\fall j2/\fall m2\).
Summing over the \(q\) pairs gives \(q\,\fall j2/\fall m2\).
To bound the error from counting the same set more than once, consider
intersections of two pair events. Each intersection requires either
three or four arcs. Since degrees are bounded, there are \(O(n)\)
intersections of the first type and \(O(n^2)\) of the second type.
A specified set of \(\ell\) arcs is contained with probability at most
\((j/m)^\ell\). The first two inclusion--exclusion bounds therefore give
the probability of containing at least one incompatible pair as
\(q\,\fall j2/\fall m2+O((1+j)^4/n^2)\).
We must also exclude directed cycles of length \(\ell\ge3\).
There are at most \(n\Delta^\ell\) such cycles. The probability
of containing one of them is at most
\(\sum_{\ell\ge3} n\Delta^\ell(j/m)^\ell=O((1+j)^3/n^2)\)
for \(j\le L\).
Multiplying the probability of avoiding all these obstructions by
\(\binom mj\) and expanding this binomial coefficient, we obtain
the following number of path sets:
\[
 \frac{m^j}{j!}\left[1-\frac{\binom j2}{m}
             -\frac{q\,\fall j2}{m^2}
             +O\!\left(\frac{(1+j)^4}{n^2}\right)\right].
 \tag{9}\label{eq:pathcount}
\]
The probability that the uniform \(j\)-subset contains any pair of
arcs meeting at a vertex is \(O(j^2/n)\), including compatible pairs.
Only such sets can be valid path sets with \(c<j\). On these sets,
replacing \(p_{j,c}\) by \(p_{j,j}\) gives a relative error
\(O(ju/n)\). The total relative error is therefore at most
\(O((1+u+j)^4/n^2)\).
Multiplying \eqref{eq:secondconditional} and \eqref{eq:pathcount}, with
\(\fall j2=j(j-1)\), we get
\[
 \E\!\left[\binom Xj\middle|U=u\right]
 =\frac{\lambda^j}{j!}\left[
  1+\frac{j}{n}\left(1-\frac{u}{a}\right)
  +\fall j2 D
  +O\!\left(\frac{(1+u+j)^4}{n^2}\right)\right].
\]
Multiplying by \(w^j\) and summing over \(j\) gives
\[
 \E[(1+w)^X\mid U=u]=
 e^{\lambda w}\left[1+\frac{\lambda w}{n}\left(1-\frac{u}{a}\right)
                  +\lambda^2 w^2 D\right]
 +O\big((1+u)^4n^{-2}\big)
\]
for \(u\le L\). Here we use the factorial bound to sum the polynomial
error and to bound the tail with \(j>L\).

It remains to average over \(U\). Expanding \eqref{eq:weights} for \(u\le L\) gives
\[
 t_u=\frac{a^u}{u!}\left[
  1+\frac{u}{n}
  +\binom u2\left(\frac1n-\frac1s\right)
  +O\!\left(\frac{(1+u)^4}{n^2}\right)\right].
\]
Summing against \(z^u\) and dividing by \(\sum_u t_u\) gives
\begin{equation}
 \E[z^U]=e^{a(z-1)}
 \left[1+\frac{a(z-1)}{n}
      +\frac{a^2}{2}(z^2-1)\left(\frac1n-\frac1s\right)\right]
  +O(n^{-2}).
 \tag{10}\label{eq:u-expansion}
\end{equation}
Summing the same expansion with an extra factor \(u\) gives
\(\E[Uz^U]=az e^{a(z-1)}+O(n^{-1})\). Substituting these two formulas
in the conditional generating function and averaging over \(U\)
proves the joint expansion. Setting \(z=1,w=-1\) gives
\eqref{eq:avoid}.
\end{proof}

\section{Degree profiles and the count distribution}
For a bipartite graph \(B\), write \(M_B(x)\) for
\(\sum_{S}x^{|S|}\), summed over its matchings, including the empty one.
Set \(p_v^+=a d^+(v)/n\) and \(p_v^-=a d^-(v)/n\), so that
\(\sum_v(p_v^++p_v^-)=2\lambda\).

We will use the following estimate to pass from generating functions
to probability laws. Write \(y=1+w\). If two probability generating
functions differ by at most \(B\) on \(|z|,|y|\le2\), Cauchy's
coefficient formula bounds the difference of the coefficients of
\(z^u y^j\) by \(B2^{-u-j}\).
The sum of these bounds, divided by two, is \(2B\). Hence the
total variation distance is at most \(2B\).

\begin{theorem}[Degree product and count limits]\label{thm:degree}
(i) For \(m\le Mn\), uniformly over \(1\le r\le n\) and \(|z|,|w|\le R\),
\begin{equation}
 \E[z^U(1+w)^X]
 = e^{a(z-1)-\lambda w}\prod_{v=1}^n(1+p_v^+w)(1+p_v^-w)
   +O_{M,R}(n^{-1}).
 \tag{11}\label{eq:degree}
\end{equation}
(ii) Suppose \(s/n\to a_*>0\) and \(m/n\to\mu<\infty\).
For each \(i\ge1\), let the \(i\)th largest outdegree divided by \(n\)
converge to \(\alpha_i\) and the \(i\)th largest indegree divided by
\(n\) converge to \(\beta_i\). Then
\(\sum_{i\ge1}(\alpha_i+\beta_i)\le\mu\).
The joint limit in total variation of \((U,X)\) consists of
\(\Pois(a_*)\) and
\[
 \Pois\!\left(a_*\left[\mu-\sum_{i\ge1}(\alpha_i+\beta_i)\right]\right)
 +\sum_{i\ge1}\bigl[\Bern(a_*\alpha_i)+\Bern(a_*\beta_i)\bigr],
\]
with all the component variables and the unused count independent.
\end{theorem}
\begin{proof}
(i) By \eqref{eq:matching}, it suffices to approximate the matching
polynomial \(M_{B_F}(x)\) at \(x=aw/n\).
Define \(\eta=x/(1+x)\), taking \(n\) large enough that \(1+x\ne0\).
Assign each edge a variable with values \(0,1\) and respective
weights \(1-\eta,\eta\). An edge is active when its variable is one.
The edge variables are independent. For complex \(x\), expectations
are defined by the same finite sums of products of weights.
Let \(I_+\) be one when there is at most one active edge at each
tail, and zero otherwise. Define \(I_-\) in the same way for heads.
If both indicators use the same edge variables, then
\((1+x)^m\E[I_+ I_-]=M_{B_F}(x)\).

We now compare two cases: independent copies of the edge variables
for the two indicators, and a common copy. Start with independent
copies, and then replace the two variables of each edge by one common
variable, one edge at a time. For an arc \(v\to v'\), fix the other
edge variables. Write \(I_+(i),I_-(i)\) for the indicators evaluated
at the value \(i\in\{0,1\}\) of the respective variable of this arc.
The change in the expectation of the product is
\[
 \eta(1-\eta)\E[(I_+(1)-I_+(0))(I_-(1)-I_-(0))].
\]
The absolute value of the product of differences is at most one.
It is zero unless another arc with tail \(v\) and another arc with
head \(v'\) are both active. As the graph is simple, these two arcs
are distinct. For every such pair, the sum of absolute weights over
the remaining edge variables is at most
\(|\eta|^2(|\eta|+|1-\eta|)^{2m}\).
Since \(|x|\le R/n\) and \(m\le Mn\), both \((1+|x|)^m\)
and \((|\eta|+|1-\eta|)^{2m}\) are bounded by constants depending
only on \(M,R\). Also, \(|\eta|=O_R(n^{-1})\).
The sum of all changes, after multiplication by \((1+x)^m\), is thus
bounded in absolute value by
\[
 C_{M,R}n^{-3}\sum_{v\to v'}d^+(v)d^-(v')
 \le C_{M,R} n^{-3}m^2=O_{M,R}(n^{-1}).
\]
Indeed, every ordered pair \((v,v')\) occurs at most once in the
sum, and \(\sum_v d^+(v)=\sum_{v'}d^-(v')=m\).

With independent copies of the edge variables, the product expectation
factors into \(\E[I_+]\E[I_-]\). For a row or column of size \(d\),
the total weight of zero or one active edge is
\((1+x)^{-d}(1+dx)\). Hence, after multiplying by \((1+x)^m\), we get
\[
 (1+x)^{-m}\prod_v(1+d^+(v)x)(1+d^-(v)x).
\]
The product is bounded by \(\exp(2m|x|)\). Replacing
\((1+x)^{-m}\) by \(e^{-mx}\) changes it by \(O_{M,R}(n^{-1})\).
This proves \eqref{eq:degree}.

(ii) Fix \(J\) and consider the \(J\) vertices with the largest
outdegrees and the \(J\) vertices with the largest indegrees.
At most \(J^2\) arcs have both a tail in the first set and a head in
the second set. Hence the sum of these degrees is at most \(m+J^2\).
Dividing by \(n\) and taking \(n\to\infty\), followed by
\(J\to\infty\), gives the bound on \(\sum_i(\alpha_i+\beta_i)\).

Write the main term in \eqref{eq:degree} as
\(e^{a(z-1)+\lambda w}\prod_p((1+pw)e^{-pw})\),
where the product runs over the \(2n\) degree parameters.
For each side of \(B_F\), the parameters outside the largest
\(J\) satisfy \(p\le M/(J+1)\), because the sum of the degrees on that
side is \(m\). The sum of their squares is therefore
\(O_M(1/(J+1))\).
As \((1+pw)e^{-pw}=1+O_R(p^2)\), we can replace these factors by one
with an error of order \(1/(J+1)\) on any fixed disk.
The remaining factors converge for fixed \(J\).
Taking \(J\to\infty\) gives
\[
 e^{a_*(z-1)+a_*[\mu-\sum_i(\alpha_i+\beta_i)]w}
 \prod_{i\ge1}(1+a_*\alpha_i w)(1+a_*\beta_i w).
\]
This is the generating function of the claimed limit.
The infinite sum of Bernoulli variables is finite almost surely,
because the sum of their expectations is finite.
The convergence on any fixed disk is uniform, so the coefficient
estimate above proves convergence in total variation.
\end{proof}

\begin{corollary}[Sharp error of the Poisson approximation]\label{cor:sharp}
Fix \(\varepsilon>0\) and \(M>0\). If \(s\ge\varepsilon n\) and
\(m\le Mn\), then for all sufficiently large \(n\),
\[
 c_{\varepsilon,M}\left(\frac1n+\frac{Q}{n^2}\right)
 \le\TV\bigl(\mathcal L(U,X),\Pois(a)\otimes\Pois(\lambda)\bigr)
 \le C_{\varepsilon,M}\left(\frac1n+\frac{Q}{n^2}\right),
\]
where \(Q=\sum_v[\binom{d^+(v)}2+\binom{d^-(v)}2]\).
If also \(s/n\to a_*>0\) and \(m/n\to\mu<\infty\), then the joint Poisson limit \(\Pois(a_*)\otimes\Pois(a_*\mu)\) holds
if and only if the maximum in- or outdegree is \(o(n)\), even without
the assumptions of convergence of the ranked degrees.
\end{corollary}
\begin{proof}
Let \(S_2=\sum_v[(p_v^+)^2+(p_v^-)^2]=2a^2(Q+m)/n^2\).
In the product above, each factor \((1+pw)e^{-pw}\) differs from one
by \(O_R(p^2)\) on bounded disks.
Since \(\sum_p p^2\le\sum_p p=2\lambda\le2M\), we may expand the
difference of the products one factor at a time. Together with the
error in \eqref{eq:degree}, this bounds the difference from the joint
Poisson generating function by \(O_{M,R}(S_2+1/n)\).
The coefficient estimate then proves the upper bound.

Setting \(z=1,w=-1\) in \eqref{eq:degree} gives
\(\Prob(X=0)=e^\lambda\prod_p(1-p)+O_M(n^{-1})\).
Using \(1-p\le e^{-p-p^2/2}\), we obtain
\[
 e^{-\lambda}-\Prob(X=0)
 \ge e^{-\lambda}(1-e^{-S_2/2})-C_M/n
 \ge c_M S_2-C_M/n.
\]
For the second lower bound, consider only \(U\).
Equation \eqref{eq:u-expansion}, which requires only
\(s\ge\varepsilon n\), gives
\[
 \Prob(U=0)-e^{-a}
 =-e^{-a}\frac{a(1+a)}{2n}+O_\varepsilon(n^{-2}).
\]
Hence the distance is also at least \(c_\varepsilon/n\).
Combining these two lower bounds gives a lower bound of order
\(S_2+1/n\). Indeed, if \(S_2\ge 2C_M/(c_M n)\), the bound on
the avoidance probability is at least \(c_M S_2/2\).
Otherwise \(S_2=O_M(1/n)\), and the bound from \(U\) suffices.
Since \(a\ge\varepsilon\) and \(m\le Mn\), this gives the
claimed lower bound in terms of \(Q\).
Finally, \(Q/n^2\to0\) if and only if the maximum in- and outdegree
is \(o(n)\). Let \(d_{\max}=\max_v\max(d^+(v),d^-(v))\).
We have \(Q\le md_{\max}\), since the sum of all degrees is \(2m\).
Conversely, \(\binom{d_{\max}}2\le Q\). These inequalities prove
the equivalence. The two-sided bound and the convergence of the two
Poisson parameters give the final assertion.
\end{proof}

\begin{corollary}[Approximation by independent Bernoulli variables]\label{cor:bernoulli}
For each \(M>0\) there is a constant \(C_M\) such that, for \(m\le Mn\)
and \(1\le r\le n\), there is a finite sum \(Y\) of independent Bernoulli
variables with \(\E Y=\lambda\) and
\[
 \TV(\mathcal L(U,X),\Pois(a)\otimes\mathcal L(Y))\le C_M/n .
\]
\end{corollary}
\begin{proof}
In \(B_F\), select all vertices whose degree is greater than \(n/8\).
Their number \(h\) is at most \(16M\), since the degree sum is
\(2m\le2Mn\).
Partition the edges into three groups: the set \(C\) of edges between two
selected vertices; the \(h\) stars of edges with exactly one selected
endpoint, of sizes \(b_1,\ldots,b_h\); and the edges of the graph \(B_0\)
induced by the unselected vertices.

Instead of requiring a matching in \(B_F\), allow any subset of \(C\),
at most one edge from each star and any matching in \(B_0\).
The polynomial for these sets is
\[
 P(x)=(1+x)^{|C|}\prod_{i=1}^h(1+b_i x)M_{B_0}(x).
\]
Each matching is counted once in \(P(x)\). Any extra set contains
a conflicting pair, that is, two edges that share an endpoint.
The number of possible conflicting pairs involving \(C\) is at most
\(2n|C|\). The remaining pairs must include a star edge and share an
unselected endpoint. For each star, the degree sum at its unselected
neighbors is at most \(m\), since they are distinct vertices in one part
of the bipartite graph. Thus there are at most \(hm\) such pairs.
Because \(|C|\le h^2\), the total number of possible pairs is
\(O_M(n)\). Summing over all subsets containing any one such pair gives
\[
 |P(x)-M_{B_F}(x)|\le O_M(n)|x|^2(1+|x|)^m
 =O_{M,R}(n^{-1})\qquad (|x|\le R/n).
\]

The matching polynomial theorem of Heilmann and Lieb \cite{hl}
gives
\[
 M_{B_0}(x)=\prod_i(1+\rho_i x),\qquad
 0<\rho_i\le4\max(1,\Delta(B_0)).
\]
Here \(\Delta(B_0)\) is the maximum degree of \(B_0\) and each
\(\rho_i\) is the square of a positive root of its matching defect
polynomial. For \(n\ge8\), the construction gives \(\rho_i\le n/2\).
Also \(b_i\le n-1\). Therefore \(P(a(y-1)/n)\) is the probability
generating function of a sum \(Y\) of independent Bernoulli variables.
The parameters are \(a/n\) for each edge of \(C\), \(ab_i/n\) for each
star and \(a\rho_i/n\) for each factor of \(M_{B_0}\).
Its mean is \(a[x]P(x)/n=ma/n=\lambda\).

For \(|z|,|y|\le2\), Equation~\eqref{eq:matching} and the polynomial
bound above give
\[
 \E[z^Uy^X]=e^{a(z-1)}P(a(y-1)/n)+O_M(n^{-1}).
\]
The Cauchy coefficient estimate in this section proves the total
variation bound. For \(n<8\), increase \(C_M\) and take any Bernoulli
sum with mean \(\lambda\).
\end{proof}

\section{Consequences}
\paragraph{Graphs with identical degree multisets.}
If two forbidden digraphs on \([n]\) have the same outdegree multiset
and the same indegree multiset, their degree products agree. By
Theorem~\ref{thm:degree} and the Cauchy estimate, their joint count
laws are within \(O_M(n^{-1})\) in total variation for \(m\le Mn\).
The rate can be attained even when every in- and outdegree is one.
For even \(n{}\ge4\) and \(r=n/2\), compare a directed cycle on \(n\) vertices
with \(n/2\) disjoint directed cycles of length two. Both have \(m=n\)
and \(\lambda=1/2\), while \(q\) is \(0\) for the former and \(n/2\)
for the latter. The difference in avoidance probabilities is
\[
 \Prob_{\rm cycle}(X=0)-\Prob_{\rm pairs}(X=0)
 =\frac{e^{-1/2}}{8n}+O(n^{-2}).
\]
We can also calculate the difference exactly using \eqref{eq:exact}.
The graph of reciprocal pairs has \(2^j\binom{n/2}{j}\) path sets
with \(j\) arcs, each with \(c=j\).
For the directed \(n\)-cycle, every proper arc subset is a path set.
For \(1\le j<n\) and \(c\ge1\), its number of path sets with \(j\) arcs
and \(c\) nontrivial paths is
\[
 \frac{n}{c}\binom{j-1}{c-1}\binom{n-j-1}{c-1}.
\]
Indeed, mark the start of one of the \(c\) selected runs around the
cycle. There are \(n\) choices for this start and the two binomial
coefficients count the compositions of \(j\) selected arcs and
\(n-j\) unselected arcs into \(c\) positive run lengths each.
Divide by \(c\) to remove the mark. The empty path set is counted
separately. Table~\ref{tab:cycle} uses these counts in \eqref{eq:exact}.

\begin{table}[htbp]
\caption{Scaled difference of avoidance probabilities for a directed cycle
and reciprocal pairs. The predicted limit is \(1/8\).}
\label{tab:cycle}
\centering
\begin{tabular}{@{}rc@{}}
\toprule
\(n\) & \(n e^{1/2}[\Prob_{\rm cycle}(X=0)-\Prob_{\rm pairs}(X=0)]\)\\
\midrule
16 & 0.14019\\
32 & 0.13234\\
64 & 0.12861\\
128& 0.12679\\
256& 0.12589\\
\bottomrule
\end{tabular}
\end{table}

\paragraph{Effect of cycle lengths.}
If each vertex has one incoming and one outgoing arc, the forbidden
positions form the graph of a permutation. The number of retained hits
in the permutation-matrix proxy has the same distribution for every
such graph, since a relabeling of the columns takes its positions to
the diagonal. The actual avoidance probabilities distinguish these
graphs according to their short cycles.

\Needspace{7\baselineskip}
\begin{theorem}[Cycle lengths and avoidance]\label{thm:cycle-lengths}
Fix \(k\ge2\). Let \(F\) and \(G\) be loopless digraphs on \([n]\) with
one incoming and one outgoing arc at every vertex. Write \(N_\ell(F)\)
for the number of directed \(\ell\)-cycles in \(F\) and \(p(F)\) for
\(\Prob_F(X=0)\). If \(N_\ell(F)=N_\ell(G)\) for \(2\le\ell<k\), then,
uniformly over \(1\le r\le n\),
\begin{equation}
 p(F)-p(G)=(-1)^{k+1}e^{-a}a^k
 \frac{N_k(F)-N_k(G)}{n^k}+O_k(n^{-k}).
 \tag{12}\label{eq:cycle-hierarchy}
\end{equation}
\end{theorem}

\begin{proof}
For a path set \(S\), write \(j=|S|\) and \(b=j-c(S)\), the number of
consecutive pairs of selected arcs. Define the polynomial
\(B_F(x,y)=\sum_{S\in\mathcal P(F)}x^j y^b\).
On a directed \(\ell\)-cycle, let a bit be one when its arc is
selected, and zero otherwise. Reading these bits around the cycle
gives a cyclic binary word. The transition matrix from one bit to
the next bit is
\[
 T(x,y)=\begin{pmatrix}1&x\\1&xy\end{pmatrix}.
\]
The weight \(x\) records each selected arc and \(y\) records each
pair of consecutive selected arcs. The trace of \(T^\ell\) counts all
binary words on the cycle with these weights. Subtract \((xy)^\ell\)
to exclude the word with all bits equal to one, which selects the
complete cycle. Let \(\rho_+,\rho_-\) be the eigenvalues of \(T\),
with \(\rho_+\to1\) as \(x\to0\).
Multiplying the contributions of all cycles gives
\[
 B_F(x,y)=\rho_+^n\prod_{\ell\ge2}
 \left[1+(\rho_-/\rho_+)^\ell-(xy/\rho_+)^\ell\right]^{N_\ell(F)}.
\]
For \(|x|\le2/n\) and \(|y|\le2\), we have \(\rho_+=1+O(x)\)
and \(\rho_-=x(y-1)/\rho_+\). The bounds are uniform for large \(n\)
because the two eigenvalues at \(x=0\) are distinct.
Each cycle factor in the product differs from one by
\(O((C/n)^\ell)\) for an absolute constant \(C\), and \(\rho_+^n\)
is bounded.
The factors for \(\ell<k\) are the same for \(F\) and \(G\).
There are at most \(n\) other factors in each product, and each is
\(1+O_k(n^{-k})\). Hence their product is \(1+O_k(n^{1-k})\).
It follows that \(|B_F-B_G|=O_k(n^{1-k})\) on this bidisk.
By Cauchy's formula the coefficients
\(d_{j,b}=[x^j y^b](B_F-B_G)\) satisfy
\[
 |d_{j,b}|\le C_k n^{1-k}(n/2)^j2^{-b}.
\]

Given \(U=u\), inclusion--exclusion and \eqref{eq:conditional}
express the difference of the avoidance probabilities as the sum of
\(d_{j,b}(-1)^j p_{j,j-b}(u)\) over \(j,b\).
Put \(L=\lfloor\log n\rfloor\). For \(j,u\le L\), we replace
\(p_{j,j-b}(u)\) by \((a/n)^j\).
By \eqref{eq:smallsets} and the coefficient bound, the absolute error
in each term is
at most \(C_k n^{-k}2^{-j-b}(1+u+j)^2\). Summing over \(j,b\)
gives an error at most \(C_k'(1+u)^2n^{-k}\).
For each graph and either weight, the sum of the absolute terms
of size \(j\) is at most \(\binom nj/\fall nj=1/j!\).
Also, \(\Prob(U=u)\le 1/u!\) by \eqref{eq:weights}.
Thus the errors from \(j>L\) or \(u>L\) are smaller than any fixed
inverse power of \(n\). Averaging over \(U\), whose second moment
is bounded, gives
\[
 p(F)-p(G)=B_F(-a/n,1)-B_G(-a/n,1)+O_k(n^{-k}).
\]

For the board of arc positions of \(F\), \(t^n B_F(-1/t,1)\)
is Gessel's cycle rook polynomial at cycle weight zero
\cite[Section~8]{gessel}.
At \(y=1\) the eigenvalues are \(1+x\) and \(0\), so
\[
 B_F(x,1)=(1+x)^n\prod_{\ell\ge2}
 [1-(x/(1+x))^\ell]^{N_\ell(F)}.
\]
We now evaluate the difference at \(x=-a/n\).
The common factors for \(\ell<k\) have product \(1+O(n^{-1})\).
The factors for \(\ell>k\) change each product by \(O_k(n^{-k})\),
since there are at most \(n\) such factors.
Finally, expanding the factors for \(\ell=k\) to first order in
\((x/(1+x))^k\) gives an error \(O_k(n^{2-2k})=O_k(n^{-k})\).
Thus the difference equals
\[
 -(1+x)^n (N_k(F)-N_k(G))(x/(1+x))^k+O_k(n^{-k}).
\]
Since \((1-a/n)^n=e^{-a}+O(n^{-1})\) and \(N_k(F)-N_k(G)=O(n)\),
this proves \eqref{eq:cycle-hierarchy}.
\end{proof}

If \(N_k(F)-N_k(G)=O(1)\), the displayed term in
\eqref{eq:cycle-hierarchy} can have the same order as the error.
The expansion alone then need not determine the sign of \(p(F)-p(G)\).

\paragraph{Triangle example.}
Let \(6\mid n\), take \(r=n/2\), and compare the union of \(n/3\)
directed triangles with the directed \(n\)-cycle. Both graphs have
\(m=n\), \(q=0\), and identical in- and outdegrees. Applying
Theorem~\ref{thm:cycle-lengths} with \(k=3\) gives
\[
 p(\text{triangles})-p(\text{cycle})
 =\frac{e^{-1/2}}{24n^2}+O(n^{-3}).
\]
For the triangle union, the path-set polynomial with \(x\) marking
arcs and \(y\) marking nontrivial path components is
\((1+3xy+3x^2y)^{n/3}\). Its coefficients in \eqref{eq:exact} give
the exact avoidance probability. At \(n=384\), the scaled difference
\(n^2 e^{1/2}[p(\text{triangles})-p(\text{cycle})]\) is \(0.04198\)
to five decimal places. The predicted limit is \(1/24\).

\begin{proposition}[Extremal values of \(q\)]\label{prop:extremal}
Fix integers \(n,\Delta\ge2\) and
\(0\le m\le\lfloor\Delta n/2\rfloor\), with \(m\le n(n-1)\).
Among digraphs with \(m\) arcs and total degree at most \(\Delta\),
write \(q_{\min}\) and \(q_{\max}\) for the minimum and maximum of \(q\).
If \(m=kn+t\) with \(0\le t<n\), then
\[
 q_{\min}=2\left[n\binom{k}{2}+kt\right]
 {}+\max\left\{0,m-\binom{n}{2}\right\}.
\]
For fixed \(\Delta\) and \(n\ge2\Delta\),
\[
 q_{\max}=(\Delta-1)m+O_\Delta(1).
\]
\end{proposition}
\begin{proof}
For the lower bound, the in- and outdegrees each sum to \(m\).
By convexity, each of the two sums of degree binomial coefficients
is smallest when \(t\) degrees are \(k+1\) and the other \(n-t\) are \(k\).
Also, at least \(\max\{0,m-\binom n2\}\) unordered vertex pairs must
be reciprocal, since there are only \(\binom n2\) unordered pairs.

We construct a graph attaining both parts of this lower bound. On the cyclic labels
\(0,\ldots,n-1\), take all directed shifts \(1,\ldots,k\), where shift
\(j\) contains the arcs \(i\to i+j\pmod n\). These cover distinct
unordered pairs for \(k<\lfloor n/2\rfloor\) and all unordered pairs
for \(k\ge\lfloor n/2\rfloor\).
If \(t=0\), the construction is complete.
If \(t>0\) and \(2k+2\le\Delta\), add \(t\) arcs of shift \(k+1\)
with tails \(0,\ldots,t-1\).
In shift \(n/2\) for even \(n\), the first \(n/2\) tails give
distinct unordered pairs.
The new arcs have distinct heads and distinct tails.
The only remaining case with \(t>0\) is \(\Delta=2k+1\), when
\(t\le\lfloor n/2\rfloor\).
Add the disjoint arcs
\(i\to i+\lfloor n/2\rfloor\) for \(0\le i<t\) if
\(k<\lfloor n/2\rfloor\), and \(2i+1\to2i\) for \(0\le i<t\)
otherwise. The latter shift \(n-1\) is unused, since \(t>0\)
implies \(k\le n-2\).
Both constructions respect the degree bound, attain the balanced
degree sums and cover exactly \(\min\{m,\binom n2\}\) unordered pairs.
This proves the formula for \(q_{\min}\).

For the upper bound, let \(b_v\) count the reciprocal neighbors of
\(v\), and set \(d_v=d^+(v)+d^-(v)\). Direct calculation gives
\[
 (\Delta-1)m-q
 =\frac12\sum_v
 \bigl[d_v(\Delta-d_v)+2d^+(v)d^-(v)-b_v\bigr]\ge0.
\]
The inequality uses \(d_v\le\Delta\) and
\(b_v\le\min\{d^+(v),d^-(v)\}\).
Each one-way complete bipartite component \(K_{\Delta,\Delta}\)
attains equality.

To approach the upper bound, take
\(J=\max(0,\lfloor m/\Delta^2\rfloor-1)\) disjoint such components.
They use \(2\Delta J\) labels and \(\Delta^2J\) arcs.
For \(n\ge2\Delta\) the remaining number of labels
\(N=n-2\Delta J\) is at least \(2\Delta\), and the remaining number
of arcs \(m'=m-\Delta^2J\) satisfies
\(0\le m'<2\Delta^2\) and \(m'\le\lfloor\Delta N/2\rfloor\).
On the remaining \(N\) cyclic labels, take the undirected edges of
cyclic distances \(1,\ldots,\lfloor\Delta/2\rfloor\).
When \(\Delta\) is odd, also add the disjoint edges
\(\{i,i+\lfloor N/2\rfloor\}\) for \(0\le i<\lfloor N/2\rfloor\).
This graph has \(\lfloor\Delta N/2\rfloor\) edges and maximum degree
at most \(\Delta\). Keep any \(m'\) edges and orient them.
The entire graph respects the degree bound, and the deficit from
\((\Delta-1)m\) is at most \((\Delta-1)m'<2\Delta^2(\Delta-1)\),
since every complete bipartite component attains equality.
This proves the stated order for \(q_{\max}\).
\end{proof}

For \(m,s\ge\varepsilon n\), substituting \(q_{\min}\) and
\((\Delta-1)m\) into \eqref{eq:avoid} gives the maximum and minimum
avoidance probabilities, respectively, up to \(O_{\varepsilon,\Delta}(n^{-2})\).
This follows from uniformity and from the coefficient
\(-e^{-\lambda}a^2/n^2\) of \(q\).

\paragraph{Dependence of the two counts.}
Given \(U=u\), all \(n(n-1)\) ordered pairs have equal probability of
appearing, and each arrangement has exactly \(n-u-r\) adjacencies.
It follows by conditioning that
\[
 \operatorname{Cov}(U,X)
 =-\frac{m}{n(n-1)}\operatorname{Var}(U)
 \qquad (n\ge2).
\]
For \(s\ge\varepsilon n\), \eqref{eq:u-expansion} gives
\(\operatorname{Var}(U)=a+O_\varepsilon(n^{-1})\) by Cauchy's formula
for the first two derivatives. Thus the covariance is
\(-\lambda/n+O_\varepsilon(m/n^3)\), with error \(O(n^{-2})\)
when \(m=O(n)\).

\section{\texorpdfstring{Open problems}{Open problems}}

\begin{question}
Let \(F,G\) be as in Theorem~\ref{thm:cycle-lengths} and
let \(k\) be the first length for which \(N_k(F)\ne N_k(G)\).
If \(s=n-r\ge k\), does the sign of \(p(F)-p(G)\) always equal
that of \((-1)^{k+1}(N_k(F)-N_k(G))\)?
\end{question}
For \(s<k\), we have \(p(F)=p(G)\). This follows from the agreement of the
path-set polynomial coefficients through degree \(s\) in \(x\).
For \(s=k\), only the terms of degree \(k\) contribute to the difference
in \eqref{eq:exact}, all with contraction weight \((n-k)!\).
Since \([x^k](B_F(x,1)-B_G(x,1))=-(N_k(F)-N_k(G))\), the difference is
\((-1)^{k+1}(n-k)![N_k(F)-N_k(G)]/A(n,r)\).
Exact enumeration of all cycle types for \(2\le n\le24\) and all \(r\)
supports the proposed ordering.

\Needspace{8\baselineskip}
\begin{question}
For fixed \(n,r,m,\Delta\), which digraphs with \(m\) arcs and
total degree at most \(\Delta\) maximize and minimize the exact
avoidance probability?
\end{question}
For fixed \(\Delta\) and \(m,s\ge\varepsilon n\), \eqref{eq:avoid}
determines the extremal values up to \(O_{\varepsilon,\Delta}(n^{-2})\).
Exact maximizers need not minimize \(q\): for \(n=4,r=1,m=4,\Delta=3\),
the minimum \(q=0\) forces a directed 4-cycle with 32 avoiding arrangements, whereas a
directed triangle with an outgoing arc to the fourth vertex has \(q=1\)
and 33 avoiding arrangements.


\end{document}